\documentclass[11pt]{amsart}
\usepackage[T1]{fontenc}
\usepackage{amsmath,amssymb,amsthm,mathtools}
\usepackage[margin=1.1in]{geometry}
\usepackage{hyperref}

\newtheorem{theorem}{Theorem}[section]
\newtheorem{proposition}[theorem]{Proposition}
\newtheorem{lemma}[theorem]{Lemma}

\newtheorem*{assumptionA}{Assumption A}
\newtheorem*{assumptionB}{Assumption B}
\theoremstyle{definition}

\theoremstyle{remark}
\newtheorem{remark}[theorem]{Remark}

\numberwithin{equation}{section}

\newcommand{\R}{\mathbb{R}}
\newcommand{\E}{\mathbb{E}}
\newcommand{\PP}{\mathbb{P}}
\newcommand{\dd}{\,\mathrm{d}}
\newcommand{\pa}{\partial}
\newcommand{\cI}{\mathcal{I}}
\newcommand{\LY}{\mathcal{L}_Y}
\newcommand{\by}{\bar y}
\newcommand{\ym}{y_-}
\newcommand{\yp}{y_+}

\title[Calibrated stochastic volatility via mutual information]{Well-posedness of calibrated stochastic\\ volatility models via mutual information}
\author{Scander Mustapha}
\thanks{\emph{Email address:} \texttt{mustapha@math.princeton.edu}}
\date{December 29, 2026}

\begin{document}

\begin{abstract}
A local volatility model reproduces given marginal distributions. To add a stochastic variance $Y$ without changing these
marginals, one divides $Y_t$ by its conditional expectation given the current position. The resulting equation,
\[
\dd X_t=\sigma(t,X_t)\,\sqrt{\frac{Y_t}{\E[Y_t\mid X_t]}}\,\dd W_t ,
\]
is singular, because the conditional expectation is not continuous in the unknown law of $(X_t,Y_t)$. We prove that it has a strong solution when $Y$ is a diffusion process which is independent of $X_0$ and $W$ and takes values in a compact subset of $(0,\infty)$, when $\sigma$ is bounded from above and below and Lipschitz in space, and when $X_0$ has a continuous positive density. There is no condition on the size of the range of $Y$. Both marginals of $(X_t,Y_t)$ are known in advance, so that the only unknown is their coupling. We measure it by the mutual information of $X_t$ and $Y_t$, and show that its dissipation controls the derivative of $x\mapsto\E[Y_t\mid X_t=x]$ in $L^2$. This is the regularity needed for the pathwise uniqueness argument of Yamada and Watanabe. We also prove that the solution is unique if the ratio of the largest and the smallest values of $Y$ is at most $e^\pi$, by comparing the joint distribution functions of two solutions.
\end{abstract}

\maketitle

\section{Introduction}\label{sec:intro}

We consider the stochastic differential equation (SDE)
\begin{equation}\label{eq:SDE}
\begin{aligned}
\dd X_t&=\sigma(t,X_t)\,\sqrt{\frac{Y_t}{\E[Y_t\mid X_t]}}\,\dd W_t,\\
\dd Y_t&=\beta(Y_t)\dd t+\gamma(Y_t)\dd B_t ,
\end{aligned}
\qquad t\in[0,T],
\end{equation}
where $W$ and $B$ are Brownian motions, $Y$ is positive, and $X_0$, $Y_0$, $W$, $B$ are independent. The conditional expectation is taken
under the unknown law of $(X_t,Y_t)$.

Such equations arise when one looks for processes with given marginals. By a theorem of Gy\"ongy \cite{Gyo86} (see also \cite{BS13}), an It\^o process $\dd X_t=\theta_t\dd W_t$ has the same
marginals as the diffusion with squared coefficient $\E[\theta_t^2\mid X_t=x]$. For \eqref{eq:SDE} the latter is $\sigma^2(t,x)$. Hence $X_t$ has the same law as the solution of
$\dd Z_t=\sigma(t,Z_t)\dd W_t$ with $Z_0=X_0$, whatever the variance $Y$. When $\sigma=1$ and $X_0=0$, one obtains martingales which have the marginals of a Brownian motion without being one
\cite{Alb08,HPRY11,JZ20,MY02,Ole08}. In finance, the prices of European options determine the marginals of the asset, and hence the function $\sigma$, but not its dynamics, and
\eqref{eq:SDE} is the standard way of introducing a stochastic variance while keeping the model calibrated. It is solved in practice by the particle method of Guyon and Henry-Labord\`ere \cite{GHL12,GHL13}.

Existence for \eqref{eq:SDE} is nevertheless known only in particular cases. The conditional expectation is not continuous with respect to the weak convergence of the law of $(X_t,Y_t)$, so that the classical theory of
McKean--Vlasov equations does not apply. Moreover it enters the diffusion coefficient, and the Fokker--Planck equation is a quasilinear system whose energy estimate in $L^2$ is only known to close when the values of $Y$ are restricted.
Abergel and Tachet \cite{AT10} proved existence for short times, under a smallness condition. Jourdain and Zhou \cite{JZ20} constructed weak solutions when $Y$ takes finitely many values, under an algebraic condition on these values
which makes a quadratic energy coercive. In their model $Y$ may also jump, with rates which depend on $X_t$. Lacker, Shkolnikov and Zhang \cite{LSZ20} obtained stationary strong solutions, and Djete \cite{Dje24} solved a related equation, in which a positive constant is
added to the variance. Equations with a regularized conditional expectation are studied in \cite{BBBS22,RT23}, and in \cite{Mus24}, where strong existence and uniqueness are proved when $Y$ does not depend on time and takes finitely many values in a small range, for small initial data.

In this paper we assume that $Y$ is independent of $W$ and takes values in a compact subset of $(0,\infty)$. Under mild assumptions on $\sigma$ and on the law of $X_0$, we prove that \eqref{eq:SDE} has a strong solution on every interval $[0,T]$, whatever the size of the range of $Y$.

The two marginals of $(X_t,Y_t)$ are known in advance, and only their coupling is unknown. The product $\nu_t$ of these marginals is therefore a known reference measure. We measure the coupling by the relative entropy of the law of $(X_t,Y_t)$ with respect to $\nu_t$, which is the mutual information of $X_t$ and $Y_t$. Both measures satisfy the same Fokker--Planck equation, except for the factor $Y_t/\E[Y_t\mid X_t]$ in the diffusion of $X$. The motion of $Y$ therefore decreases the entropy, and the contribution of the motion of $X$ is bounded by a quantity which depends only on the known density of $X_t$. The dissipation of the entropy, in contrast with that of a quadratic energy, is coercive whatever the range of $Y$, and it bounds the derivative of $x\mapsto\E[Y_t\mid X_t=x]$ in $L^2$. This provides the compactness which is needed to construct a solution of the Fokker--Planck equation. It also shows that the conditional expectation is H\"older continuous of order $\frac12$ in $x$, which is what the theorem of Yamada and Watanabe \cite{YW71} requires in order to obtain a strong solution.

Given the function $M(t,x)=\E[Y_t\mid X_t=x]$, the solution is unique. The uniqueness of $M$ itself does not follow from the mutual information, and we prove it by another method. We compare the joint distribution functions of two solutions, and show that the nonlinear term is monotone for a suitable norm if the ratio of the largest and the smallest values of $Y$ is at most $e^\pi$. For larger values of this ratio uniqueness is open.

The independence of $W$ and $B$ is used throughout the paper. In applications the Brownian motions of the asset and of its variance are usually correlated. The Fokker--Planck equation then contains a mixed derivative, which also contributes to the evolution of the mutual information. We also assume that $X_0$ has a positive density, which excludes a deterministic initial position. These two cases will be considered in future work.

In Section~\ref{sec:formal} we compute the evolution of the mutual information, assuming that the solution is smooth. We then make this computation rigorous. We discretize the marginals in Section~\ref{sec:weights}, construct the joint law by an implicit scheme in Section~\ref{sec:step}, and pass to the limit in Section~\ref{sec:limit}. Section~\ref{sec:strong} gives the strong solution, and Section~\ref{sec:uniq} contains the proof of uniqueness.

\subsection{Assumptions and notation}
The law of $Y_0$ is denoted by $\lambda$.

\begin{assumptionA}
There are constants $0<\ym\le\yp<\infty$ such that, with $K:=[\ym,\yp]$, the law $\lambda$ is supported in $K$. The functions
$\beta,\gamma:\R\to\R$ are bounded, $\beta$ is Lipschitz, and $|\gamma(y)-\gamma(y')|^2\le C|y-y'|$. The solution of the second equation of \eqref{eq:SDE} stays in $K$ whenever
it starts in $K$.
\end{assumptionA}

By the theorem of Yamada and Watanabe \cite{YW71}, the equation for $Y$ has a unique strong solution. An example is the Jacobi process, for which
$\gamma(y)^2=(y-\ym)(\yp-y)$ and $\beta(y)=c-y$ on $K$, with $c\in K$.

\begin{assumptionB}
\begin{enumerate}
\item[(a)] The function $\sigma:[0,T]\times\R\to[\sigma_-,\sigma_+]$ is Borel, where
$0<\sigma_-\le\sigma_+<\infty$, and there is a constant $L_\sigma$ with
$|\sigma(t,x)-\sigma(t,x')|\le L_\sigma|x-x'|$ for all $t,x,x'$.
\item[(b)] $X_0$ has a density $m_0$ which is continuous, bounded and positive everywhere, and
$s_0:=\E[X_0^2]<\infty$.
\end{enumerate}
\end{assumptionB}

A solution of \eqref{eq:SDE} is a continuous adapted process $(X,Y)$ on a filtered probability space with two independent Brownian motions $W$ and $B$, such that $X_0$ and $Y_0$ are independent and have the laws $m_0(x)\dd x$ and $\lambda$, and such that \eqref{eq:SDE} holds. The conditional expectation is understood as $M(t,X_t)$, where $M:[0,T]\times\R\to K$ is a Borel function with $M(t,X_t)=\E[Y_t\mid X_t]$ almost surely for almost every $t$.

Under Assumption~B, the Fokker--Planck equation of the local volatility model,
\begin{equation}\label{eq:dupire}
\pa_tm=\tfrac12\pa_{xx}(\sigma^2m),\qquad m(0)=m_0,
\end{equation}
has a unique weak solution $m$ in $L^2(0,T;H^1(\R))\cap C([0,T];L^2(\R))$. We write $\rho=\sigma^2m$, and
\[
R=\frac{\yp}{\ym},\qquad \kappa=\frac{(\yp-\ym)^2}{4\,\ym\yp}.
\]

Our main result involves two quantities. The first one is the mutual information, which measures the coupling of $X_t$ and $Y_t$, as explained above. Let $\mu_t$ be the law of $(X_t,Y_t)$ and $\lambda_t$ the law of $Y_t$. We set
\[
H(X_t;Y_t)=\int_{\R\times K}\log\frac{\dd\mu_t}{\dd(m(t)\dd x\otimes\lambda_t)}\,\dd\mu_t ,
\]
and $H(X_t;Y_t)=+\infty$ if $\mu_t$ has no density with respect to the product of its marginals. It is nonnegative, and it vanishes if and only if $X_t$ and $Y_t$ are independent. The second one is the Fisher information of a positive function $f$ on $\R$,
\[
\cI(f)=\int_\R\frac{|f'|^2}{f}\dd x .
\]
We shall use it for $f=\rho(t)$, which is known in advance, in order to bound the mutual information.

\subsection{Main result}
\begin{theorem}\label{thm:main}
Suppose that Assumptions~A and~B hold. Then \eqref{eq:SDE} has a continuous solution $(X,Y)$ on $[0,T]$ which is adapted to the augmented
filtration generated by $X_0$, $Y_0$, $W$ and $B$. Moreover:
\begin{enumerate}
\item[(i)] $X_t$ has density $m(t)$ for every $t\in[0,T]$.
\item[(ii)] The number $J:=\int_0^T\cI(\rho(t))\dd t$ is finite, and there is a Borel function $M:[0,T]\times\R\to K$ such that
$\E[Y_t\mid X_t]=M(t,X_t)$ for almost every $t$, and
\[
\int_0^T\!\!\int_\R \rho\,|\pa_xM|^2\dd x\dd t\le C_M,\qquad C_M:=\frac{(\yp-\ym)^2\kappa R}4\,J .
\]
\item[(iii)] For every $t\in[0,T]$,
\[
H(X_t;Y_t)\le\frac\kappa4\int_0^t\cI(\rho(s))\dd s .
\]
\end{enumerate}
\end{theorem}

Theorem~\ref{thm:uniq} shows that this solution is unique if $R\le e^\pi$.

If $Y$ takes finitely many values, the Fokker--Planck equation of $(X_t,Y)$ is a cross-diffusion system, and entropy methods are classical for such systems \cite{Jun15}. The entropy which we use does not depend on the number of
values, and it is defined for every law of $Y$.

\section{The evolution of the mutual information}\label{sec:formal}

Let $\nu_t=m(t,x)\dd x\otimes\lambda_t(\dd y)$ be the product of the marginals of $\mu_t$, and write $H(t)=H(X_t;Y_t)$. For this calculation we assume that $\mu_t=u\,\nu_t$ with $u$ smooth and positive, and that all differentiations and integrations by parts below are justified. In particular,
\[
\int_K u(t,x,y)\,\lambda_t(\dd y)=1,\qquad
M(t,x)=\int_K y\,u(t,x,y)\,\lambda_t(\dd y).
\]
The discrete proof in Section~\ref{sec:step} allows arbitrary laws $\lambda_t$ on $K$.

Write $\LY\psi=\frac12\gamma^2\psi''+\beta\psi'$ for the generator of $Y$. Since $W$ and $B$ are independent, the joint law and the product of its marginals satisfy
\begin{align*}
\pa_t\mu_t&=\tfrac12\pa_{xx}\Big(\sigma^2\,\frac yM\,\mu_t\Big)+\LY^*\mu_t,\\
\pa_t\nu_t&=\tfrac12\pa_{xx}(\sigma^2\nu_t)+\LY^*\nu_t .
\end{align*}
Here $\LY^*$ acts in $y$. The two equations differ only in the flux in $x$. Both measures vary with time, and differentiating the relative entropy and using conservation of mass gives
\[
H(t)=\int\log u\,\dd\mu_t,\qquad
H'(t)=\langle\pa_t\mu_t,\log u\rangle-\langle\pa_t\nu_t,u\rangle .
\]

We insert the two equations and first collect the terms which contain $\LY^*$. The same generator acts on both measures, so that the motion of $Y$ can only decrease the relative entropy. More precisely, since
$u\,\LY\log u=\LY u-\frac12\gamma^2u\,|\pa_y\log u|^2$,
these terms are equal to
\[
\int (u\,\LY\log u-\LY u)\dd\nu_t
=-\tfrac12 D_Y(t),\qquad
D_Y(t)=\int\gamma^2|\pa_y\log u|^2\dd\mu_t .
\]
This is the dissipation of relative entropy under a common diffusion, as in de Bruijn's identity \cite{Sta59}. In particular the drift $\beta$ cancels.

There remain the terms with derivatives in $x$, where the two equations are different. The one which comes from $\pa_{xx}(\sigma^2\nu_t)$ vanishes, since $\int_K\pa_xu\,\dd\lambda_t=0$. We integrate the other one by parts and obtain
\[
-2H'(t)-D_Y(t)
=\int_\R\int_K\pa_x\log u\;\pa_x\Big(\rho\,\frac{yu}{M}\Big)\lambda_t(\dd y)\dd x .
\]
To separate the known density $\rho$ from the conditional law, we put $b=\pa_xM/M$ and, for fixed $(t,x)$,
\[
I=\int_K|\pa_x\log u|^2u\,\dd\lambda_t,\qquad
E=\int_K\pa_x\log u\;\pa_x\Big(\frac{yu}{M}\Big)\dd\lambda_t
=\int_K\frac yM|\pa_x\log u|^2u\,\dd\lambda_t-b^2 .
\]
The second expression of $E$ follows from $\int_K y\,\pa_xu\,\dd\lambda_t=\pa_xM$. Expanding the derivative of the product with $\rho$ gives the balance
\begin{equation}\label{eq:balance}
-2H'(t)=\int_\R\big(\rho E+\pa_x\rho\,b\big)\dd x+D_Y(t).
\end{equation}
The factor $\rho$ carries all the dependence on the local volatility in the spatial flux. We next show that $E$ controls both $I$ and $b^2$, so that the term of indefinite sign can be estimated in terms of $\cI(\rho)$.

The following inequalities hold at each point $(t,x)$ for any probability measure $\lambda_t$ on $K$.

\begin{lemma}\label{lem:alg}
Let $u>0$ with $\int_Ku\,\lambda_t(\dd y)=1$ and $I<\infty$, and suppose that this integral and
$M=\int_Kyu\,\lambda_t(\dd y)$ may be differentiated under the integral sign. Then
\[
E\ge\frac IR,\qquad \Big(\frac{\pa_xM}M\Big)^2\le\kappa\,E .
\]
Consequently, for all $w>0$ and $w'\in\R$,
\begin{equation}\label{eq:absorb}
\Big|w'\,\frac{\pa_xM}M\Big|\le\frac12\,wE+\frac\kappa2\,\frac{|w'|^2}w .
\end{equation}
\end{lemma}

\begin{proof}
Let $\phi=\pa_x\log u$, $b=\pa_xM/M$ and $p(\dd y)=u\,\lambda_t(\dd y)$. Differentiating the two integrals gives
\[
\int_K\phi\dd p=0,\qquad \int_K\frac yM\,\phi\dd p=b .
\]
Since $\pa_x(yu/M)=\frac{yu}M(\phi-b)$ and $\int_K\frac yM\dd p=1$, it follows that
\[
E=\int_K\frac yM\,\phi\,(\phi-b)\dd p=\int_K\frac yM\,(\phi-b)^2\dd p .
\]
Now $y/M\ge1/R$ and $\phi$ has mean zero, so $E\ge\frac1R\int_K(\phi-b)^2\dd p=\frac1R(I+b^2)\ge\frac IR$. This is the first
inequality.

For the second, $\phi$ and $\frac yM-1$ both have mean zero under $p$, and therefore
\[
b=\int_K\Big(\frac yM-1\Big)\phi\dd p=\int_K\Big(\frac yM-1\Big)(\phi-b)\dd p .
\]
By the Cauchy--Schwarz inequality with the weight $y/M$,
\[
b^2\le E\int_K\frac My\Big(\frac yM-1\Big)^2\dd p=E\,\Big(M\int_K\frac{p(\dd y)}y-1\Big).
\]
Since $(y-\ym)(\yp-y)\ge0$, we have $\frac1y\le\frac{\ym+\yp-y}{\ym\yp}$, and the last bracket is at most
$\frac{(M-\ym)(\yp-M)}{\ym\yp}\le\kappa$. Finally, \eqref{eq:absorb} follows from $|w'b|\le|w'|\sqrt{\kappa E}$ and Young's
inequality.
\end{proof}

We can now estimate the mutual information. Applying \eqref{eq:absorb} with $w=\rho$ and $w'=\pa_x\rho$ in \eqref{eq:balance}, and using $E\ge I/R$, we obtain
\begin{equation}\label{eq:formal}
H'(t)+\frac1{4R}\int_\R\rho\,I\dd x+\frac12D_Y(t)
\le\frac\kappa4\,\cI(\rho(t)).
\end{equation}
Independence at time zero gives $H(0)=0$. Integration up to $t$ bounds $H(t)$ as in Theorem~\ref{thm:main}(iii). Taking $t=T$ and using $H(T)\ge0$ yields
$\int_0^T\!\int_\R\rho\,I\dd x\dd t\le\kappa RJ$.
Finally, let $c=\frac12(\ym+\yp)$. Since $\int_K\pa_xu\,\dd\lambda_t=0$, the Cauchy--Schwarz inequality gives
\begin{equation}\label{eq:Mx}
|\pa_xM|^2=\Big|\int_K(y-c)\sqrt u\;\frac{\pa_xu}{\sqrt u}\,\lambda_t(\dd y)\Big|^2\le\frac{(\yp-\ym)^2}4\,I .
\end{equation}
Multiplying by $\rho$ and integrating gives the constant $C_M$ in Theorem~\ref{thm:main}(ii).

\section{Discretization of the marginals}\label{sec:weights}

The law of the variance evolves according to the forward equation
\[
 \pa_s\eta_s=\LY^*\eta_s,\qquad
 \LY^*\eta=\tfrac12\pa_{yy}(\gamma^2\eta)-\pa_y(\beta\eta).
\]
We use this equation for any initial probability $\eta_0$ on $K$. Its solution is the law of the variance diffusion started from $\eta_0$, by superposition and uniqueness in law. The derivatives are taken in the sense of distributions on $\R$, so that atoms at the ends of $K$ are allowed. For $\psi\in C^2(K)$ it reads
\begin{equation}\label{eq:gen}
 \int_K\psi\,\dd(\eta_s-\eta_0)
 =\int_0^s\!\int_K\LY\psi\,\dd\eta_r\dd r .
\end{equation}
In particular, for each $g\in C(K)$, $\int_K g\,\dd(\eta_s-\eta_0)\to0$ as $s\downarrow0$, uniformly over $\eta_0$. This follows first for $g\in C^2(K)$ by \eqref{eq:gen}, and then by uniform approximation.

We begin with the density $m$. Weak solutions of \eqref{eq:dupire} are understood by writing the equation in divergence form,
\begin{equation}\label{eq:div}
\pa_tm=\frac12\pa_x\big(\sigma^2\,\pa_xm+2\sigma\,\pa_x\sigma\,m\big).
\end{equation}
Since $\sigma$ is Lipschitz in $x$, the coefficients are bounded and measurable, and $m_0\in L^1\cap L^\infty\subset L^2$. Existence and
uniqueness are classical, and testing with the negative part of $m$ shows that $m\ge0$.

\begin{lemma}\label{lem:marg}
Under Assumption~B, the following hold.
\begin{enumerate}
\item[(i)] Each $m(t)$ is a probability density with $\int_\R x^2m(t)\dd x\le s_0+\sigma_+^2t$, and $t\mapsto m(t)\dd x$ is narrowly
continuous.
\item[(ii)] $m$ is bounded, and for each $r>0$ it is bounded from below by a positive constant on $[0,T]\times[-r,r]$.
\item[(iii)] $\int_0^T\cI(m(t))\dd t$ and $\int_0^T\cI(\rho(t))\dd t$ are finite.
\end{enumerate}
\end{lemma}

\begin{proof}
(i) Let $\chi_k(x)=\chi(x/k)$, where $\chi\in C_c^\infty(\R)$ is even, non-increasing on $[0,\infty)$, equal to $1$ on $[-1,1]$ and to $0$ outside
$[-2,2]$. Testing with $\chi_k$ and using $\int_{|x|\le2k}m(s)\dd x\le2\sqrt k\,\|m(s)\|_{L^2}$, we get
\[
\Big|\int_\R m(t)\chi_k\dd x-\int_\R m_0\chi_k\dd x\Big|\le\frac{\sigma_+^2\|\chi''\|_\infty}{2k^2}\int_0^t\!\!\int_{|x|\le2k}m(s)\dd x\dd s
\le\frac{C}{k^{3/2}} .
\]
Letting $k\to\infty$, we find $\int_\R m(t)\dd x=1$. We next test with $x^2\chi_k$, whose second derivative is at most $2+C1_{\{|x|\ge k\}}$ with $C$
independent of $k$. Thus
\[
\int_\R x^2\chi_k\,m(t)\dd x\le s_0+\sigma_+^2t+\frac{C\sigma_+^2}2\int_0^t\!\!\int_{|x|\ge k}m(s)\dd x\dd s ,
\]
and the last term tends to zero. Narrow continuity follows from the continuity in $L^2(\R)$ and the conservation of mass.

(ii) By Aronson's theorem \cite{Aro68}, $m(t,x)=\int_\R G(t,x;z)\,m_0(z)\dd z$ with
\[
\frac{e^{-C|x-z|^2/t}}{C\sqrt t}\le G(t,x;z)\le\frac{C\,e^{-|x-z|^2/(Ct)}}{\sqrt t},\qquad 0<t\le T .
\]
The upper bound shows that $m$ is bounded. For $|x|\le r$, we integrate the lower bound over $|z-x|\le\sqrt t$ and get
$m(t,x)\ge\frac{2e^{-C}}C\inf_{|z|\le r+\sqrt T}m_0(z)>0$. For $t=0$ we use that $m_0$ is continuous and positive.

(iii) We estimate the entropy $\int_\R m\log m\dd x$. Since $\log m$ cannot be used as a test function, we take
$\log\frac{m+\delta}\delta$ with $\delta\in(0,1]$, which belongs to $L^2(0,T;H^1(\R))$. Let
$b_\delta(z)=\int_0^z\log\frac{z'+\delta}\delta\dd z'$. By \eqref{eq:div} and the chain rule,
\[
\int_\R b_\delta(m(T))\dd x-\int_\R b_\delta(m_0)\dd x
=-\frac12\int_0^T\!\!\int_\R\big(\sigma^2\,\pa_xm+2\sigma\,\pa_x\sigma\,m\big)\frac{\pa_xm}{m+\delta}\dd x\dd t .
\]
By Young's inequality, $\big|2\sigma\,\pa_x\sigma\,\frac{m\,\pa_xm}{m+\delta}\big|\le\frac12\frac{\sigma^2|\pa_xm|^2}{m+\delta}+2L_\sigma^2m$, and
therefore
\[
\int_\R b_\delta(m(T))\dd x+\frac{\sigma_-^2}4\int_0^T\!\!\int_\R\frac{|\pa_xm|^2}{m+\delta}\dd x\dd t
\le\int_\R b_\delta(m_0)\dd x+L_\sigma^2T .
\]
Now $b_\delta(z)=e_\delta(z)-(1+\log\delta)z$, where $e_\delta(z)=\int_0^z(1+\log(z'+\delta))\dd z'$ decreases to $z\log z$ as $\delta\downarrow0$.
Since $m_0$ and $m(T)$ have the same mass, we may replace $b_\delta$ by $e_\delta$. On the left we use $e_\delta(z)\ge z\log z$, and on the
right monotone convergence, which applies because $e_1(m_0)$ is integrable. In the limit,
\[
\int_\R m(T)\log m(T)\dd x+\frac{\sigma_-^2}4\int_0^T\cI(m(t))\dd t\le\int_\R m_0\log m_0\dd x+L_\sigma^2T .
\]
The right-hand side is at most $\log\|m_0\|_\infty+L_\sigma^2T$. The first term is at least
$-\frac12\log\big(2\pi e(s_0+\sigma_+^2T)\big)$ by (i), since the Gaussian law maximizes the differential entropy for a given second
moment. Hence $\int_0^T\cI(m(t))\dd t<\infty$. Finally, $\pa_x\rho/\sqrt\rho=\sigma\,\pa_xm/\sqrt m+2\,\pa_x\sigma\,\sqrt m$ gives
$\cI(\rho(t))\le2\sigma_+^2\,\cI(m(t))+8L_\sigma^2$.
\end{proof}

\begin{lemma}\label{lem:avg}
Let $\omega$ be a finite measure on $[0,T]$, and let $(s,x)\mapsto f_s(x)>0$ be measurable with
$f_s\in H^1_{\rm loc}(\R)$ for $\omega$-almost every $s$ and
$\int(f_s+|f_s'|)\,\omega(\dd s)\in L^1_{\rm loc}(\R)$. Then
$\cI\big(\int f_s\,\omega(\dd s)\big)\le\int\cI(f_s)\,\omega(\dd s)$.
\end{lemma}
\begin{proof}
By the Cauchy--Schwarz inequality,
$|\int f_s'\,\omega(\dd s)|^2\le\int f_s\,\omega(\dd s)\int\frac{|f_s'|^2}{f_s}\,\omega(\dd s)$. We divide by the first
factor and integrate over $x$.
\end{proof}

We now discretize the time. Let $\tau=T/N$ and $t_n=n\tau$. We cannot use the values $m(t_n)$, because the derivative of $m$ in $x$ is only controlled in mean over time. We keep $m_0$ as initial density, and for $n\ge1$ we use the averages
\begin{equation}\label{eq:weightsLV}
m_n=\frac1\tau\int_{t_{n-1}}^{t_n}m(s)\dd s,\qquad \bar\rho_n=\int_0^T\omega_n(s)\,\rho(s)\dd s,\qquad
\omega_n(s)=\frac{(\tau-|s-t_{n-1}|)_+}{\tau^2} .
\end{equation}
The functions $\omega_n$ are chosen in such a way that $m_n$ and $\bar\rho_n$ satisfy a discrete version of \eqref{eq:dupire}. We denote by $m^\tau$ and $\bar\rho^\tau$ the functions equal to $m_n$ and $\bar\rho_n$ on $(t_{n-1},t_n]$.

\begin{lemma}\label{lem:disc}
There are constants $C_*$ and, for each $r>0$, $c_r>0$ and $C_r$, which do not depend on $n$ and $N$, such that the following hold for $1\le n\le N$.
\begin{enumerate}
\item[(i)] $0<m_n,\bar\rho_n\le C_*$ on $\R$, $m_n,\bar\rho_n\ge c_r$ on $[-r,r]$, and $\bar\rho_n\in H^1_{\rm loc}(\R)$. The bounds hold also for $m_0$.
\item[(ii)] $\frac{m_n-m_{n-1}}\tau=\frac12\bar\rho_n''$ in the sense of distributions.
\item[(iii)] $\tau\sum_{i\le n}\cI(\bar\rho_i)\le\int_0^{t_n}\cI(\rho(s))\dd s$.
\item[(iv)] $\int_0^T\!\int_{-r}^r|\pa_xm^\tau|^2\dd x\dd t\le C_r$, and $m^\tau\to m$, $\bar\rho^\tau\to\rho$ in $L^1_{\rm loc}([0,T]\times\R)$ as $\tau\to0$.
\end{enumerate}
\end{lemma}
\begin{proof}
The function $\omega_n$ has integral $1$ for $n\ge2$ and $\frac12$ for $n=1$, and it vanishes outside $[0,t_n]$. With Lemma~\ref{lem:marg}(ii), this gives the bounds in (i). Moreover $\int_\R|\pa_x\rho|^2\dd x\le\|\rho\|_\infty\,\cI(\rho)$, so that $\bar\rho_n\in H^1_{\rm loc}(\R)$.

For (ii) and $n\ge2$ we integrate $m(s)-m(s-\tau)=\frac12\pa_{xx}\int_{s-\tau}^s\rho(\theta)\dd\theta$ over $s\in[t_{n-1},t_n]$. A given time $\theta$ is counted for a set of $s$ of length $(\tau-|\theta-t_{n-1}|)_+$, so that
\[
\frac{m_n-m_{n-1}}\tau=\frac1{2\tau^2}\,\pa_{xx}\int_0^T(\tau-|\theta-t_{n-1}|)_+\,\rho(\theta)\dd\theta=\frac12\,\bar\rho_n'' .
\]
For $n=1$ we integrate $m(s)-m_0=\frac12\pa_{xx}\int_0^s\rho(\theta)\dd\theta$ over $s\in[0,\tau]$, with the same result.

Since $\tau\sum_{i\le n}\omega_i\le1_{[0,t_n]}$, Lemma~\ref{lem:avg} gives
\[
\tau\sum_{i\le n}\cI(\bar\rho_i)\le\int_0^T\tau\sum_{i\le n}\omega_i(s)\,\cI(\rho(s))\dd s\le\int_0^{t_n}\cI(\rho(s))\dd s ,
\]
which is (iii). By the same lemma,
\[
\int_0^T\!\!\int_\R|\pa_xm^\tau|^2\dd x\dd t\le\|m\|_\infty\,\tau\sum_{n=1}^N\cI(m_n)\le\|m\|_\infty\int_0^T\cI(m(t))\dd t .
\]
Finally, except for $\bar\rho^\tau$ on the first step, $m^\tau$ and $\bar\rho^\tau$ are averages of $m$ and $\rho$ over times at distance at most $2\tau$, and hence converge in $L^1_{\rm loc}$.
\end{proof}

\section{The implicit scheme}\label{sec:step}

We construct an implicit approximation of the joint law of $(X_t,Y_t)$. We prove that each time step has a solution, and that the discrete mutual information satisfies the estimate of Section~\ref{sec:formal}.

Let $\Omega=(-L,L)$ and $t_j=j\tau$. Since $Y$ evolves autonomously, its marginal law $\lambda_t$ is known at every time. We use the exact values $\lambda_j:=\lambda_{t_j}$ together with the weights $m_j,\bar\rho_j$ of \eqref{eq:weightsLV}. At time $t_{n-1}$ we know the joint measure on $\Omega\times K$,
\[
 m_{n-1}(x)\dd x\,\underbrace{u_{n-1}(x,y)\lambda_{n-1}(\dd y)}_{\text{conditional law of $Y$ given $X=x$}} .
\]
We start with $u_0=1$ by independence. To find $u_n$ we separate the two motions.

First, we keep the position $X=x$ fixed and evolve the conditional law $\pi(s)$ of the variance for a time $\tau$. We suppress $x$ in the notation.
\[
\left\{\begin{aligned}
&\pi(0)=u_{n-1}\lambda_{n-1},\\
&\pa_s\pi=\tfrac12\pa_{yy}(\gamma^2\pi)-\pa_y(\beta\pi),
 \qquad 0<s<\tau .
\end{aligned}\right.
\]
Next, we keep the variance $Y=y$ fixed. We use the density of the resulting law $\pi(\tau)$ with respect to $\lambda_n$ as input to the implicit step in $x$.
\[
\left\{\begin{aligned}
&v_n:=\frac{\dd\pi(\tau)}{\dd\lambda_n},\\[3pt]
&\frac{m_nu_n-m_{n-1}v_n}\tau
 =\frac12\pa_{xx}\Big(\bar\rho_n\,\frac{y\,u_n}{M_n}\Big),\\[3pt]
&M_n(x)=\int_K y\,u_n(x,y)\,\lambda_n(\dd y),\quad u_n(\pm L,y)=1 .
\end{aligned}\right.
\]

Let $\mathcal U_n$ consist of bounded measurable maps $y\mapsto u(\cdot,y)$ from $K$ into $H^1(\Omega)$ such that
\[
 u\ge\delta\ \text{for some }\delta>0,\qquad
 \int_Ku(\cdot,y)\,\lambda_n(\dd y)=1,\qquad u(\pm L,\cdot)=1 .
\]
We identify functions equal for $\lambda_n$-almost every $y$. We understand the equation in $x$ weakly, testing against $H^1_0(\Omega)$ for $\lambda_n$-almost every $y$.

\begin{proposition}\label{prop:step}
Given $u_{n-1}\in\mathcal U_{n-1}$, the variance step defines $v_n\in\mathcal U_n$. For every such $v_n$ the position step admits a solution $u_n\in\mathcal U_n$.
\end{proposition}
\begin{proof}
Let $Q(y',\dd y)$ be the conditional law of $Y_{t_{n-1}}$ given $Y_{t_n}=y'$ under the autonomous dynamics of $Y$. Weighting the initial law by $u_{n-1}(x,\cdot)$ weights the law of the entire variance path by $u_{n-1}(x,Y_{t_{n-1}})$. Conditioning on its endpoint gives
\begin{equation}\label{eq:back}
 v_n(x,y')=\int_K u_{n-1}(x,y)\,Q(y',\dd y).
\end{equation}
This average preserves the lower bound of $u_{n-1}$ and its boundary values $1$ at $\pm L$. Its integral against $\lambda_n$ is one since $\pi(\tau)$ is a probability.
Averaging also preserves the uniform $H^1(\Omega)$ bound, so $v_n\in\mathcal U_n$.

It remains to advance the position. The equations for different values of $y$ are coupled only through the conditional mean $M_n$. We first prescribe a continuous function $A:\overline\Omega\to K$ in its place. We shall then choose $A$ so that the solution has conditional mean $A$.

Let $\by=\int_K y\,\dd\lambda_n$. The boundary condition $u_n=1$ implies $M_n=\by$ at both endpoints. We therefore take $A(\pm L)=\by$. For a given $A$, it is convenient to solve for the flux $q_A=\bar\rho_n y u^A/A$, since this avoids differentiating $A$. The equation for $q=q_A(\cdot,y)$ is
\begin{equation}\label{eq:linear}
 c_A q-\tfrac12q''=f\quad\text{in }\Omega,\qquad q=g\quad\text{at }\pm L,
\end{equation}
where
\[
 c_A=\frac{m_n A}{\tau\bar\rho_n y},\qquad
 f=\frac{m_{n-1}v_n}{\tau},\qquad
 g=\frac{\bar\rho_n y}{\by}.
\]
By Lemma~\ref{lem:disc}(i), $0<c_A\le c^*$ uniformly in $A$ and $y$. The Dirichlet problem has a unique weak solution in $H^1(\Omega)$ \cite[Chapter 8]{GT01}. Since $v_n$ is bounded away from zero and $m_{n-1}$ is bounded below on $\overline\Omega$, we can choose $\delta>0$ so small that $c^*\delta\le f$ in $\Omega$ and $\delta\le g$ at the endpoints, uniformly in $y$. The constant $\delta$ is then a subsolution, so the weak maximum principle gives $q_A\ge\delta$.

Testing \eqref{eq:linear} with $q_A-g$ and using Poincar\'e's inequality gives
\[
 \|q_A\|_{H^1}\le C\big(\|f\|_{L^2}+\|g\|_{H^1}\big).
\]
The right-hand side is bounded uniformly in $y$ by Lemma~\ref{lem:disc}(i) and the definition of $\mathcal U_n$. The same estimate applied to the difference of two solutions gives continuous dependence on the data $(c_A,f,g)$ in $L^\infty\times L^2\times H^1$. Indeed, for data $(c_i,f_i,g_i)$ the difference $q_1-q_2$ solves \eqref{eq:linear} with coefficient $c_1$, source $f_1-f_2-(c_1-c_2)q_2$ and boundary values $g_1-g_2$.

For fixed $A$, the maps $y\mapsto c_A(\cdot,y)$ and $y\mapsto g(\cdot,y)$ are continuous into $L^\infty(\Omega)$ and $H^1(\Omega)$, respectively. Since $v_n\in\mathcal U_n$, the map $y\mapsto v_n(\cdot,y)$ is measurable into $H^1(\Omega)$, so $y\mapsto f(\cdot,y)$ is measurable into $L^2(\Omega)$. Composing this measurable dependence of the data on $y$ with the continuous solution map shows that $y\mapsto q_A(\cdot,y)$ is measurable into $H^1(\Omega)$. Together with the uniform bound above, this allows us to integrate $q_A$ against $\lambda_n$ in $H^1(\Omega)$.

We can now compute the conditional mean produced by $A$. Since $u^A=Aq_A/(\bar\rho_n y)$ need not yet integrate to one, we divide its first moment by its mass. The common factor $A/\bar\rho_n$ cancels, giving
\[
 \Theta_n(A)=\frac{\int_K y\,u^A\,\dd\lambda_n}{\int_K u^A\,\dd\lambda_n}
 =\frac{\bar q_{A}}{\hat q_{A}},\qquad
 \bar q_{A}=\int_Kq_A\,\dd\lambda_n,\qquad \hat q_{A}=\int_K\frac{q_A}{y}\,\dd\lambda_n .
\]
As a weighted average of $y$, $\Theta_n(A)$ takes values in $K$, and its boundary values are $\by$. Both $\bar q_{A}$ and $\hat q_{A}$ are uniformly bounded in $H^1(\Omega)$ and $\hat q_{A}\ge\delta/\yp$. Differentiating $\bar q_{A}=\Theta_n(A)\hat q_{A}$ thus gives
\[
 \|(\Theta_n(A))'\|_{L^2}
 \le\frac{\yp}{\delta}\big(\|\bar q_{A}'\|_{L^2}+\yp\|\hat q_{A}'\|_{L^2}\big)\le C_n .
\]
By Cauchy--Schwarz, $\Theta_n$ maps the following set into itself:
\[
\mathcal K_n=\left\{A\in C(\overline\Omega;K):
\begin{array}{l}
 A(-L)=A(L)=\by,\\
 |A(x)-A(x')|\le C_n|x-x'|^{1/2}\quad(x,x'\in\overline\Omega)
\end{array}\right\}.
\]
This set contains the constant $\by$, is convex and closed in the uniform norm, and is compact by the Arzel\`a--Ascoli theorem.

If $A_j\to A$ uniformly in $\mathcal K_n$, the difference estimate above gives
\[
 \|q_{A_j}(\cdot,y)-q_A(\cdot,y)\|_{H^1}
 \le C\|(c_{A_j}-c_A)q_A\|_{L^2}\le C_n'\|A_j-A\|_\infty .
\]
Hence $\bar q_{A_j}$ and $\hat q_{A_j}$ converge uniformly to $\bar q_{A}$ and $\hat q_{A}$. Since the denominators are bounded away from zero, $\Theta_n$ is continuous on $\mathcal K_n$. Schauder's theorem \cite[Corollary 11.2]{GT01} gives a fixed point $M_n=\Theta_n(M_n)$, which belongs to $H^1(\Omega)$ by the derivative estimate.

It remains to check that the trial density at this fixed point already has mass one. Put $u_n=M_nq_{M_n}/(\bar\rho_n y)$ and $U=\int_Ku_n\,\dd\lambda_n$. By the bounds just proved and Lemma~\ref{lem:disc}(i), $u_n$ is bounded away from zero and is a bounded measurable function of $y$ with values in $H^1(\Omega)$. At the endpoints $u_n=1$. The fixed point identity gives
\[
 \bar\rho_n U=M_n\hat q_{M_n}=\bar q_{M_n}.
\]
Integrating the position equation over $\lambda_n$ therefore gives
\[
 \frac{m_nU-m_{n-1}}\tau=\tfrac12\pa_{xx}(\bar\rho_n U).
\]
By Lemma~\ref{lem:disc}(ii), $U=1$ solves the same equation. Subtracting and testing with $V=\bar\rho_n(U-1)\in H^1_0(\Omega)$ yields
\[
 \int_\Omega\frac{m_n}{\tau\bar\rho_n}V^2\dd x
 +\frac12\int_\Omega |V'|^2\dd x=0 .
\]
Thus $U=1$, so $u_n\in\mathcal U_n$ and its conditional mean is $\Theta_n(M_n)=M_n$.
\end{proof}

We now estimate the entropy of the solution. Write $h_n(u)=\int_Ku\log u\,\dd\lambda_n$.

\begin{proposition}[Entropy estimate]\label{prop:entropy}
Let $u_n$ be obtained from $u_{n-1}$ by one time step of the scheme, and let
$I_n=\int_K|\pa_xu_n|^2/u_n\,\lambda_n(\dd y)$. Then
\begin{equation}\label{eq:stepent}
\int_\Omega m_n\,h_n(u_n)\dd x+\frac\tau{4R}\int_\Omega\bar\rho_n\,I_n\dd x
\le\int_\Omega m_{n-1}\,h_{n-1}(u_{n-1})\dd x+\frac{\tau\kappa}4\int_\Omega\frac{|\bar\rho_n'|^2}{\bar\rho_n}\dd x.
\end{equation}
\end{proposition}
\begin{proof}
For the variance step, Jensen's inequality in \eqref{eq:back} gives
\begin{equation}\label{eq:dataproc}
 h_n(v_n)\le h_{n-1}(u_{n-1}) .
\end{equation}
For the position step, write $u=u_n$ and $M=M_n$. Since $y\mapsto u(\cdot,y)$ is bounded and measurable into $H^1(\Omega)$, we may differentiate the normalization and the conditional mean under the integral sign. Thus $M\in H^1(\Omega)$ and, for almost every $x$,
\[
\int_K\pa_xu\,\dd\lambda_n=0,\qquad
M'=\int_K y\,\pa_xu\,\dd\lambda_n,\qquad
|M'|^2\le\frac{(\yp-\ym)^2}4 I_n .
\]
The last inequality follows from \eqref{eq:Mx} with $\lambda_n$ in place of $\lambda_t$.

For almost every $y$ with respect to $\lambda_n$, the function $\log u(\cdot,y)$ belongs to $H^1_0(\Omega)$. We take it as test
function in the position equation and integrate over $\lambda_n$.

Since $v_n\,\dd\lambda_n$ is a probability measure at each $x$, Jensen's inequality gives
\[
 \int_Kv_n\log\frac{u}{v_n}\,\dd\lambda_n\le\log\int_Ku\,\dd\lambda_n=0 .
\]
Writing $\log u=\log v_n+\log(u/v_n)$ in the term involving $v_n$, we obtain
\[
\int_K(m_nu-m_{n-1}v_n)\log u\,\lambda_n(\dd y)\ge m_n\,h_n(u)-m_{n-1}\,h_n(v_n).
\]

On the right-hand side, integration by parts in $x$ gives the same identity as in \eqref{eq:balance}, with $\lambda_n$ held fixed and $\bar\rho_n$ in place of $\rho$. Combining this identity with the preceding inequality yields
\[
\int_\Omega\big(m_nh_n(u)-m_{n-1}h_n(v_n)\big)\dd x
\le-\frac\tau2\int_\Omega\Big(\bar\rho_nE+\bar\rho_n'\,\frac{M'}M\Big)\dd x .
\]
We apply \eqref{eq:absorb} with $w=\bar\rho_n$ and $w'=\bar\rho_n'$, and then $E\ge I_n/R$. Finally $h_n(v_n)\le h_{n-1}(u_{n-1})$ by \eqref{eq:dataproc}.
\end{proof}

\section{The Fokker--Planck equation}\label{sec:limit}

To prove Theorem~\ref{thm:main}, we first construct the joint laws of position and variance. In this section we pass to the limit in the implicit scheme and show that these laws solve the nonlinear Fokker--Planck equation. The next section uses them to construct a strong solution.

\begin{proposition}\label{prop:FPE}
Under Assumptions~A and~B, there is a narrowly continuous family $(\mu_t)_{t\in[0,T]}$ of
probability measures on $\R\times K$, with marginals $m(t)\dd x$ and $\lambda_t$ and with $\mu_0=m_0\dd x\otimes\lambda$, such that the
following hold.
\begin{enumerate}
\item[(i)] For almost every $t$ we have $\mu_t(\dd x,\dd y)=m(t,x)\dd x\,p(t,x,\dd y)$. The conditional mean
$M(t,x)=\int_Ky\,p(t,x,\dd y)$ satisfies $\int_0^T\!\int_\R\rho|\pa_xM|^2\dd x\dd t\le C_M$.
\item[(ii)] In the sense of distributions on $(0,T)\times\R^2$,
\begin{equation}\label{eq:FPEtime}
\pa_t\mu_t=\frac12\pa_{xx}\Big(\frac{\sigma^2\,y}M\,\mu_t\Big)+\frac12\pa_{yy}\big(\gamma^2\mu_t\big)-\pa_y\big(\beta\,\mu_t\big).
\end{equation}
\item[(iii)] For every $t\in[0,T]$, the relative entropy of $\mu_t$ with respect to $m(t)\dd x\otimes\lambda_t$ is at most
$\frac\kappa4\int_0^t\cI(\rho(s))\dd s$.
\end{enumerate}
\end{proposition}

The difficulty in passing to the limit in \eqref{eq:FPEtime} is that the denominator $M$ depends on the very law $\mu_t$ we seek. We will obtain strong convergence of the conditional means. For the laws themselves, the following weak convergence result will suffice.

\begin{lemma}\label{lem:stable}
For $z\in S:=(0,T)\times\R$ and $N\ge1$ let $p^N(z,\cdot)$ be a probability on $K$, depending measurably on $z$. Write $\langle p^N,\psi\rangle(z)=\int_K\psi(y)\,p^N(z,\dd y)$. Along a subsequence there are probabilities $p(z,\cdot)$ such that
\[
\langle p^N,\psi\rangle\rightharpoonup\langle p,\psi\rangle\ \text{ weakly-$*$ in }L^\infty(S)\qquad\text{for all }\psi\in C(K).
\]
In particular, if the functions $a^N$ converge to $a$ in $L^1_{\rm loc}(\overline S)$, then $\int_Sg\,a^N\langle p^N,\psi\rangle\to\int_Sg\,a\,\langle p,\psi\rangle$ for every bounded $g$ with bounded support.
\end{lemma}
\begin{proof}
By weak-$*$ compactness and a diagonal extraction, the limit exists for every $\psi$ in a countable dense subset of $C(K)$, and hence for every $\psi\in C(K)$. It is linear and nonnegative in $\psi$, and equal to $1$ for $\psi=1$. By the Riesz representation theorem it is given by probabilities $p(z,\cdot)$. The last assertion follows from $|\langle p^N,\psi\rangle|\le\|\psi\|_\infty$.
\end{proof}

\begin{proof}[Proof of Proposition~\ref{prop:FPE}]
Fix $N\ge1$ and $L>0$. We divide $[0,T]$ into $N$ steps of length $\tau=T/N$ and work on $\Omega=(-L,L)$. Starting from $u_0^N=1$, successive applications of Proposition~\ref{prop:step} give the densities and their conditional means
\[
 (u_k^N,M_k^N)_{k=1}^N,\qquad
 M_k^N(x)=\int_K y\,u_k^N(x,y)\,\lambda_k(\dd y).
\]
Here $k$ labels the time step and $N$ the discretization. We suppress the superscript $N$ in calculations on a fixed grid.
Summing \eqref{eq:stepent} over the first $k$ steps and using $h_0(u_0)=0$ and Lemma~\ref{lem:disc}(iii), we obtain for $1\le k\le N$
\begin{equation}\label{eq:discrete}
\int_\Omega m_k\,h_k(u_k)\dd x+\frac\tau{4R}\sum_{i=1}^k\int_\Omega\bar\rho_i\,I_i\dd x
\le\frac\kappa4\int_0^{t_k}\cI(\rho(s))\dd s .
\end{equation}
Since $h_N(u_N)\ge0$, this and the bound on $|M_k'|^2$ in the proof of Proposition~\ref{prop:entropy} give
\begin{equation}\label{eq:discreteM}
\tau\sum_{k=1}^N\int_\Omega\bar\rho_k\,I_k\dd x\le\kappa RJ,\qquad
\tau\sum_{k=1}^N\int_\Omega\bar\rho_k\,|M_k'|^2\dd x\le C_M .
\end{equation}
These bounds are independent of both $N$ and $L$, with $J=\int_0^T\cI(\rho(s))\dd s$.

We now take $L=N$, so that the interval $(-N,N)$ expands to $\R$ as $\tau=T/N$ tends to zero. On each interval $(t_{k-1},t_k]$ we set
\[
 (u^N,M^N,m^N,\bar\rho^N)=(u_k^N,M_k^N,m_k,\bar\rho_k).
\]
For $|x|\ge N$ we extend $u^N$ by $1$ and $M^N$ by $\int_K y\,\dd\lambda_k$. Below we fix $r>0$ and take $N>r$. The constants may depend on $r$ but are independent of $N$.

We now use the second bound in \eqref{eq:discreteM} to obtain spatial regularity. On $[-r,r]$ we have $\bar\rho^N\ge c_r$. By \eqref{eq:discreteM}, $\pa_xM^N$ is bounded in
$L^2((0,T)\times(-r,r))$. By Lemma~\ref{lem:disc}(i) and (iv), $m^NM^N$ is then bounded in $L^2(0,T;H^1(-r,r))$.

To control variation in time, we combine the two steps of the scheme into a single equation for the conditional moments. Let $p_k(x,\dd y)=u_k(x,y)\lambda_k(\dd y)$. For fixed $x$, let $\pi$ start from $p_{k-1}(x,\cdot)$ as in Section~\ref{sec:step}. Its average over the variance step is $\bar p_k(x,\cdot)=\tau^{-1}\int_0^\tau\pi(s)\dd s$. Applying \eqref{eq:gen} to this step and integrating the position equation against $\psi\,\dd\lambda_k$ gives, for $\psi\in C^2(K)$,
\begin{equation}\label{eq:twosteps}
\frac{m_k\int_K\psi\dd p_k-m_{k-1}\int_K\psi\dd p_{k-1}}\tau
=\frac12\,\pa_{xx}\Big(\frac{\bar\rho_k}{M_k}\int_Ky\psi\dd p_k\Big)+m_{k-1}\int_K\LY\psi\,\dd\bar p_k .
\end{equation}
The last term is bounded by $C_*\|\LY\psi\|_\infty$.

Taking $\psi(y)=y$ in \eqref{eq:twosteps} gives
\[
\frac{m_kM_k-m_{k-1}M_{k-1}}\tau=\frac12\,(\bar\rho_kZ_k)''+B_k,\qquad
Z_k=\frac1{M_k}\int_Ky^2u_k\,\lambda_k(\dd y)\in K .
\]
Here $B_k$ is the bounded last term of \eqref{eq:twosteps}. As in \eqref{eq:Mx}, we have $|Z_k'|^2\le C\,I_k$. Since $\bar\rho_k$ and $Z_k$ are bounded,
\[
|(\bar\rho_kZ_k)'|^2\le C\Big(\frac{|\bar\rho_k'|^2}{\bar\rho_k}+\bar\rho_k\,I_k\Big).
\]
We sum over $k$ and use Lemma~\ref{lem:disc}(iii) and \eqref{eq:discreteM}, to obtain
\[
\tau\sum_{k=1}^N\Big\|\frac{m_kM_k-m_{k-1}M_{k-1}}\tau\Big\|_{H^{-1}(-r,r)}^2\le C .
\]
By the compactness theorem of Dreher and J\"ungel \cite[Theorem 1]{DJ12}, which is a version of the Aubin--Lions lemma for
functions that are piecewise constant in time, $(m^NM^N)$ is relatively compact in $L^2((0,T)\times(-r,r))$.

By a diagonal extraction over increasing intervals $[-r,r]$, we obtain a subsequence along which $m^NM^N$, $m^N$ and $\bar\rho^N$ converge almost everywhere on $[0,T]\times\R$, the last two to $m$ and $\rho$, respectively,
by Lemma~\ref{lem:disc}(iv). As $m>0$, there is a Borel function $M$ with values in $K$ such that
\begin{equation}\label{eq:Mconv}
M^N\to M\ \text{ almost everywhere},\qquad \pa_xM^N\rightharpoonup\pa_xM\ \text{ weakly in }L^2_{\rm loc}.
\end{equation}
Since $\bar\rho^N$ is bounded, $\sqrt{\bar\rho^N}\,\pa_xM^N\rightharpoonup\sqrt\rho\,\pa_xM$ weakly in $L^2_{\rm loc}$. By \eqref{eq:discreteM} and the
lower semicontinuity of the norm, $\int_0^T\!\int_\R\rho|\pa_xM|^2\dd x\dd t\le C_M$.

We now turn to the conditional laws. Let $p^N(t,x,\dd y)=u^N(t,x,y)\,\lambda_k(\dd y)$ for $t\in(t_{k-1},t_k]$, and let $p$ be a limit given by Lemma~\ref{lem:stable}. For $\psi(y)=y$ the lemma says that $M^N=\langle p^N,y\rangle\rightharpoonup\langle p,y\rangle$. By \eqref{eq:Mconv} this limit is $M$, so that $M$ is the conditional mean of $p$.

We can now pass to the limit in \eqref{eq:twosteps}. Let $\varphi\in C_c^\infty([0,T)\times\R)$ and $\psi\in C^2(K)$. We multiply by $\tau\varphi(t_{k-1},x)$, integrate in $x$ and sum over $k$, by parts on the left. In the last term, the remark after \eqref{eq:gen} allows us to replace $\bar p_k$ by $p_{k-1}$, and a shift of the index then gives $m_kp_k$ in place of $m_{k-1}p_{k-1}$. For $N$ large we obtain
\begin{multline*}
-\iint\pa_t\varphi\;m^N\langle p^N,\psi\rangle\dd x\dd t-\int_\R\varphi(0,\cdot)\,m_0\dd x\int_K\psi\dd\lambda\\
=\iint\Big(\frac12\,\pa_{xx}\varphi\;\frac{\bar\rho^N}{M^N}\,\langle p^N,y\psi\rangle+\varphi\,m^N\langle p^N,\LY\psi\rangle\Big)\dd x\dd t+o(1).
\end{multline*}
The coefficients $m^N$ and $\bar\rho^N/M^N$ converge to $m$ and $\sigma^2m/M$ in $L^1_{\rm loc}$, by Lemma~\ref{lem:disc}(iv) and \eqref{eq:Mconv}. Lemma~\ref{lem:stable} therefore applies to each term. With $\mu_t=m(t,x)\dd x\,p(t,x,\dd y)$ the limit is
\begin{equation}\label{eq:weaklim}
-\int_0^T\!\!\int\pa_t\varphi\,\psi\dd\mu_t\dd t-\int_\R\varphi(0,\cdot)\,m_0\dd x\int_K\psi\dd\lambda
=\int_0^T\!\!\int\Big(\frac{\sigma^2y}{2M}\,\pa_{xx}\varphi\,\psi+\varphi\,\LY\psi\Big)\dd\mu_t\dd t .
\end{equation}
Linear combinations of the products $\varphi\psi$ are dense in the test functions, together with their derivatives up to the second order. This proves (ii).

Up to now $\mu_t$ is defined for almost every $t$. For $\varphi(t,x)=\theta(t)\chi(x)$, \eqref{eq:weaklim} says that $t\mapsto\int\chi\psi\dd\mu_t$ is equal almost everywhere to a Lipschitz function, with the value $\int_\R\chi m_0\dd x\int_K\psi\dd\lambda$ at $t=0$. The first marginals $m(t)\dd x$ are tight and $K$ is compact. Hence $(\mu_t)$ has a narrowly continuous version, with $\mu_0=m_0\dd x\otimes\lambda$. Letting $\chi$ increase to $1$, we see that the second marginal solves the forward equation of $Y$ with initial value $\lambda$, and it is therefore $\lambda_t$. This completes the proof of (i).

Finally, we integrate \eqref{eq:discrete} over $t\in[s,s']\subset[0,T]$. For every $r>0$ this gives
\[
\int_s^{s'}\!\!\int_{-r}^rm^N\,h_k(u^N)\dd x\dd t\le\frac\kappa4\int_s^{s'}\!\int_0^{(t+\tau)\wedge T}\cI(\rho(\theta))\dd\theta\dd t .
\]
The left-hand side is the relative entropy of $m^Np^N\dd x\dd t$ with respect to $m^N\lambda_k\dd x\dd t$ on $[s,s']\times[-r,r]\times K$. These measures converge narrowly to $\mu_t\dd t$ and $m(t)\dd x\,\lambda_t\dd t$, by Lemma~\ref{lem:stable}, Lemma~\ref{lem:disc}(iv) and the continuity of $\lambda_t$. Relative entropy is lower semicontinuous, and we let $N\to\infty$ and then $r\to\infty$. Since $s$ and $s'$ are arbitrary, (iii) holds for almost every $t$, and for every $t$ by narrow continuity.
\end{proof}

\section{The strong solution}\label{sec:strong}

Proposition~\ref{prop:FPE} provides the laws $\mu_t$ and the function $M$. Once $M$ is known, the first equation of \eqref{eq:SDE} is an ordinary stochastic differential equation, whose coefficient is only H\"older continuous of order $\frac12$ in $x$. In dimension one this is sufficient for pathwise uniqueness, by the argument of Yamada and Watanabe \cite{YW71}. We need it with a H\"older constant which depends on time.

\begin{lemma}\label{lem:pu}
Let $\alpha$ be a bounded Borel function on $[0,T]\times\R$. Suppose that for every $r>0$ there is $\Lambda_r\in L^1(0,T)$ such that, for almost every $t$,
\[
|\alpha(t,x)-\alpha(t,x')|^2\le\Lambda_r(t)\,|x-x'|\qquad\text{for all }x,x'\in[-r,r].
\]
Let $(Y_t)$ be a given adapted continuous process with values in $K$. Then pathwise uniqueness holds for $\dd X_t=\sqrt{Y_t}\,\alpha(t,X_t)\dd W_t$.
\end{lemma}
\begin{proof}
Let $X^1$ and $X^2$ be two solutions with the same $X_0$, $Y$ and $W$. Let $\Delta=X^1-X^2$, and let $T_r$ be the first time at which $|X^1|$ or $|X^2|$ reaches $r$. As in \cite{YW71} we apply It\^o's formula to a smooth approximation of $|\Delta|$. Let $a_k=e^{-k(k+1)/2}$, so that $\int_{a_k}^{a_{k-1}}\frac{\dd z}{kz}=1$. We can choose a continuous function $\psi_k\ge0$ supported in $(a_k,a_{k-1})$ with $\psi_k(z)\le\frac2{kz}$ and $\int\psi_k=1$. The function $\zeta_k(x)=\int_0^{|x|}\int_0^z\psi_k(z')\dd z'\dd z$ is of class $C^2$, with $|\zeta_k'|\le1$ and $\zeta_k''(x)=\psi_k(|x|)$, and it increases to $|x|$ as $k\to\infty$. The stochastic integral in It\^o's formula has mean zero, and
\[
\E\,\zeta_k(\Delta_{t\wedge T_r})
=\frac12\,\E\int_0^{t\wedge T_r}\psi_k(|\Delta_s|)\,Y_s\,\big|\alpha(s,X^1_s)-\alpha(s,X^2_s)\big|^2\dd s
\le\frac{\yp}k\int_0^T\Lambda_r(s)\dd s ,
\]
since the factor $|\Delta_s|$ from the H\"older bound cancels the singularity of $\psi_k$. We let $k\to\infty$ and then $r\to\infty$, and conclude that $\Delta=0$.
\end{proof}

\begin{proof}[Proof of Theorem~\ref{thm:main}]
Let $(\mu_t)$ and $M$ be given by Proposition~\ref{prop:FPE}. The bound on $\pa_xM$ allows us to choose a version of $M$ which is regular in $x$. By Lemma~\ref{lem:marg}(ii), $\rho$ is bounded from below on $[0,T]\times[-r,r]$, so that the function
\[
\Gamma_r(t)=\int_{-r}^r|\pa_xM(t,z)|^2\dd z
\]
is integrable on $[0,T]$ for every $r>0$. We replace $M(t,x)$ by the upper limit of its averages over $[x-\varepsilon,x+\varepsilon]$ as $\varepsilon\downarrow0$. This Borel function is equal to $M$ almost everywhere, and for almost every $t$ it is continuous in $x$, with
\[
|M(t,x)-M(t,x')|^2\le\Gamma_r(t)\,|x-x'|\qquad\text{for all }x,x'\in[-r,r],
\]
by the Cauchy--Schwarz inequality. We now fix this function, set $\alpha=\sigma M^{-1/2}$, and consider the system
\begin{equation}\label{eq:frozentime}
\dd X_t=\sqrt{Y_t}\,\alpha(t,X_t)\dd W_t,\qquad \dd Y_t=\beta(Y_t)\dd t+\gamma(Y_t)\dd B_t ,
\end{equation}
in which $M$ is no longer required to be a conditional expectation.

The laws $\mu_t$ come from a weak solution of this system. Indeed \eqref{eq:FPEtime} is its Fokker--Planck equation, with the bounded drift $(0,\beta)$ and the bounded diffusion matrix $\mathrm{diag}(y\alpha^2,\gamma^2)$. By the superposition principle \cite{Fig08,Tre16}, there is a continuous process $(X,Y)$ with laws $(\mu_t)$ which solves the associated martingale problem. The first Brownian motion is given by $\dd W_t=(\sqrt{Y_t}\,\alpha(t,X_t))^{-1}\dd X_t$. On an extension of the probability space there is a Brownian motion $B$ which drives the equation of $Y$, and we may choose it with $\langle W,B\rangle=0$, because the diffusion matrix is diagonal. By L\'evy's theorem $(W,B)$ is a two-dimensional Brownian motion, and it is independent of $(X_0,Y_0)$.

This solution can be constructed on the given probability space if \eqref{eq:frozentime} has the property of pathwise uniqueness. For the second equation this is the theorem of Yamada and Watanabe. Given $Y$, we apply Lemma~\ref{lem:pu} to the first one. The bound on the increments of $M$ and the Lipschitz continuity of $\sigma$ give for almost every $t$ and all $x,x'\in[-r,r]$
\[
|\alpha(t,x)-\alpha(t,x')|\le\frac{\sigma_+}{2\ym^{3/2}}\big(\Gamma_r(t)\,|x-x'|\big)^{1/2}+\frac{L_\sigma}{\ym^{1/2}}\,|x-x'| .
\]
As $|x-x'|\le2r$, the assumption of the lemma holds with $\Lambda_r=\frac{\sigma_+^2}{2\ym^3}\,\Gamma_r+\frac{4rL_\sigma^2}{\ym}$. Weak existence and pathwise uniqueness give a solution $(X,Y)$ of \eqref{eq:frozentime} on the given probability space, which is adapted to the augmented filtration generated by $X_0$, $Y_0$, $W$ and $B$ \cite{YW71}. They also give uniqueness in law, so that $(X_t,Y_t)$ has the law $\mu_t$ for every $t$. By Proposition~\ref{prop:FPE}(i), $M(t,\cdot)$ is the conditional mean of $\mu_t$ for almost every $t$. Hence $\E[Y_t\mid X_t]=M(t,X_t)$, and $(X,Y)$ solves \eqref{eq:SDE}. The assertions (i)--(iii) of the theorem are those of Proposition~\ref{prop:FPE} on $(\mu_t)$ and $M$.
\end{proof}

\section{Uniqueness}\label{sec:uniq}

In Section~\ref{sec:strong} we have seen that the solution of \eqref{eq:SDE} is unique once the function $M$ is known. It remains to show that two solutions have the same $M$. We prove this when the range of $Y$ is not too large.

\begin{theorem}\label{thm:uniq}
Suppose that Assumptions~A and~B hold and that
\begin{equation}\label{eq:epi}
R=\frac\yp\ym\le e^\pi .
\end{equation}
Then pathwise uniqueness holds for \eqref{eq:SDE} on $[0,T]$, and all the solutions have the same law. In particular the solution of Theorem~\ref{thm:main} is unique.
\end{theorem}

Nothing is assumed on the solutions which are compared. In particular they need not satisfy the estimates of Theorem~\ref{thm:main}.

The mutual information does not help here, because it measures the distance to independence and not the distance between two solutions. Instead we compare the joint distribution functions of the two solutions. We first show that their difference decreases, up to the effect of the motion of $Y$, if a certain inequality holds for any two probability measures on $K$. We then prove this inequality, which is where the condition $R\le e^\pi$ appears. The last part contains the justification of the computation.

\subsection{Reduction to an inequality on $K$}
Let $(X,Y)$ and $(\tilde X,\tilde Y)$ be two solutions of \eqref{eq:SDE}, possibly on different probability spaces. Their marginals are the same. For $Y$ and $\tilde Y$ this is clear, since they solve the same equation. The law of $X_t$ and the law of $\tilde X_t$ are measure-valued solutions of \eqref{eq:dupire}. By the superposition principle \cite{Fig08}, such a solution is the family of the marginals of a weak solution of $\dd Z_t=\sigma(t,Z_t)\dd W_t$, which is unique in law because $\sigma$ is Lipschitz in $x$. Hence $X_t$ and $\tilde X_t$ both have the density $m(t)$. Only the joint laws can differ, and we measure this by
\[
\Phi(t,x,y)=\PP(X_t\le x,\,Y_t\le y)-\PP(\tilde X_t\le x,\,\tilde Y_t\le y).
\]
This function vanishes at $t=0$, and also for $y=\yp$ since the marginals in $x$ are equal. We have to show that it remains equal to zero.

We fix $t$ and $x$ and consider the conditional laws of the variance,
\[
p(\dd y)=\PP(Y_t\in\dd y\mid X_t=x),\qquad\tilde p(\dd y)=\PP(\tilde Y_t\in\dd y\mid\tilde X_t=x),
\]
with means $M=\int_Ky\,p(\dd y)$ and $\tilde M=\int_Ky\,\tilde p(\dd y)$. For $y\in K$ we set
\begin{equation}\label{eq:FG}
\begin{aligned}
\mathsf F(y)&=\int_{[\ym,y]}p(\dd z)-\int_{[\ym,y]}\tilde p(\dd z),\\
\mathsf G(y)&=\frac1M\int_{[\ym,y]}z\,p(\dd z)-\frac1{\tilde M}\int_{[\ym,y]}z\,\tilde p(\dd z).
\end{aligned}
\end{equation}
Thus $\mathsf F$ compares the two conditional laws, and $\mathsf G$ compares the probabilities $\frac zMp(\dd z)$ and $\frac z{\tilde M}\tilde p(\dd z)$, which appear in the Fokker--Planck equations because of the coefficient of \eqref{eq:SDE}. Both functions depend also on $t$ and $x$, and vanish at $y=\yp$. By the definition of $\Phi$,
\[
\Phi(t,x,y)=\int_{-\infty}^xm(t,x')\,\mathsf F(t,x',y)\dd x',\qquad\text{that is,}\qquad\pa_x\Phi=m\,\mathsf F .
\]
We subtract the Fokker--Planck equations \eqref{eq:FPEtime} of the two solutions and integrate once in $x$ and once in $y$. This gives
\begin{equation}\label{eq:Phi}
\pa_t\Phi=\frac12\,\pa_x(\rho\,\mathsf G)+\frac12\,\pa_y(\gamma^2\pa_y\Phi)-\beta\,\pa_y\Phi .
\end{equation}
The conditional expectations, which make the equation nonlinear, only appear in $\mathsf G$.

Recall that $\rho=\sigma^2m$. We now multiply \eqref{eq:Phi} by $\Phi$ and integrate with respect to $\dd x\,\frac{\dd y}y$. The reason for the weight $\frac1y$ will be seen below. In the first term we integrate by parts in $x$ and use $\pa_x\Phi=m\,\mathsf F$. In the two others we integrate by parts in $y$. The term $-\frac12\int\gamma^2|\pa_y\Phi|^2\frac{\dd y}y$ has a good sign and absorbs the other derivatives of $\Phi$, so that they contribute at most a multiple of $\Phi^2$. We obtain
\begin{equation}\label{eq:energyPhi}
\frac{\dd}{\dd t}\int_\R\int_K\Phi^2\,\frac{\dd y}y\dd x\le C\int_\R\int_K\Phi^2\,\frac{\dd y}y\dd x-\int_\R m\,\rho\,\Big(\int_K\mathsf F\,\mathsf G\,\frac{\dd y}y\Big)\dd x .
\end{equation}
Suppose that the integral in brackets is nonnegative for every $t$ and $x$. Then Gronwall's lemma gives $\Phi=0$. We have thus reduced the uniqueness of $M$ to an inequality for two probability measures on $K$, in which $t$ and $x$ play no role.

\subsection{The inequality}
\begin{lemma}\label{lem:monotone}
Let $p$ and $\tilde p$ be two probability measures on $K$, with means $M$ and $\tilde M$, and let $\mathsf F$ and $\mathsf G$ be defined by \eqref{eq:FG}. If $R\le e^\pi$, then
\[
\int_K\mathsf F(y)\,\mathsf G(y)\,\frac{\dd y}y\ge0 .
\]
\end{lemma}
To see why this can be expected, suppose for a moment that $y$ varies little in $K$. Then $\frac yMp$ is close to $p$, so that $\mathsf G$ is close to $\mathsf F$, and the integral is close to that of $\mathsf F^2$. In general $\mathsf G$ contains two other terms, and we have to know for which $R$ they can be absorbed.

\begin{proof}
We first express $\mathsf G$ in terms of $\mathsf F$. Let
\[
P(y)=\frac1{\tilde M}\int_{[\ym,y]}z\,\tilde p(\dd z)
\]
be the second term in the definition of $\mathsf G$. We have
\[
\frac yMp-\frac y{\tilde M}\tilde p=\frac1M\Big(y\,(p-\tilde p)-(M-\tilde M)\,\frac y{\tilde M}\tilde p\Big),\qquad M-\tilde M=\int_Ky\,(p-\tilde p)(\dd y)=-\int_K\mathsf F\dd z ,
\]
and an integration by parts in $y$ gives
\[
M\,\mathsf G(y)=y\,\mathsf F(y)-\int_{\ym}^y\mathsf F\dd z+P(y)\int_K\mathsf F\dd z .
\]
The main term is $y\,\mathsf F$, and with the weight $\frac1y$ its contribution is exactly $\int_K\mathsf F^2\dd y$.

The function $P$ increases from $0$ to $1$, and it is therefore an average of the step functions $1_{\{y\ge a\}}$ with $a\in K$. As the right-hand side is affine in $P$, it is enough to prove the inequality when $P=1_{\{y\ge a\}}$. In this case the formula becomes
\[
M\,\mathsf G=\begin{cases}y\,\mathsf F-A,\quad A(y)=\int_{\ym}^y\mathsf F\dd z,&\text{for }y<a,\\[4pt]
y\,\mathsf F+\tilde A,\quad\tilde A(y)=\int_y^{\yp}\mathsf F\dd z,&\text{for }y\ge a.\end{cases}
\]
The two sides of $a$ are now independent of each other, and we show that each of them has a nonnegative contribution.

On the left of $a$ we use the variable $z=\log(y/\ym)$, which runs over an interval $[0,\ell]$ with $\ell\le\log R$, and write $A=\sqrt y\,\phi$. Since $A'(y)=\mathsf F$, we have $y\,\mathsf F=\pa_zA=\sqrt y\,(\pa_z\phi+\frac12\phi)$, and hence $y\,\mathsf F-A=\sqrt y\,(\pa_z\phi-\frac12\phi)$. The contribution is
\[
\int_{\ym}^a\mathsf F\,(y\,\mathsf F-A)\,\frac{\dd y}y=\int_0^\ell\Big(\pa_z\phi+\frac12\phi\Big)\Big(\pa_z\phi-\frac12\phi\Big)\dd z=\int_0^\ell\Big(|\pa_z\phi|^2-\frac14\phi^2\Big)\dd z .
\]
The function $\phi$ vanishes at $z=0$. By Wirtinger's inequality
\[
\int_0^\ell|\pa_z\phi|^2\dd z\ge\Big(\frac\pi{2\ell}\Big)^2\int_0^\ell\phi^2\dd z ,
\]
and the factor is at least $\frac14$ because $\ell\le\log R\le\pi$. On the right of $a$ we write $\tilde A=\sqrt y\,\phi$. The signs of $\pa_z\phi+\frac12\phi$ and $\pa_z\phi-\frac12\phi$ are both changed, and we find the same integral, over an interval of length at most $\log R$. Here $\phi$ vanishes at the other end, for $y=\yp$, and the same argument applies.
\end{proof}

\subsection{Proof of Theorem~\ref{thm:uniq}}
It remains to justify \eqref{eq:energyPhi}. If the coefficients $\beta$ and $\gamma$ were smooth, we could differentiate in $y$, and the computation made above would be correct. We therefore replace them by smooth coefficients, do the computation, and pass to the limit. This works because the constant $C$ in \eqref{eq:energyPhi} does not depend on the derivative of $\gamma$.

We first write \eqref{eq:Phi} in a form which contains no derivative in $y$. Let $f(y)=\eta([\ym,y])$, where $\eta$ is a finite signed measure on $K$ with $\eta(K)=0$. If $Y$ starts from $\eta$, then at time $t$ the function $f$ has become
\[
\mathsf S_tf(y)=\int_K\PP(Y_t\le y\mid Y_0=y')\,\eta(\dd y').
\]
We claim that
\begin{equation}\label{eq:mild}
\Phi(t)=\frac12\int_0^t\mathsf S_{t-s}\,\pa_x(\rho\,\mathsf G)(s)\dd s .
\end{equation}
In words, the motion of $X$ creates the difference $\frac12\pa_x(\rho\,\mathsf G)(s)\dd s$ at time $s$, which is then transported by the motion of $Y$ until time $t$. To prove it, we fix $y$ and let $q(s,y')=\PP(Y_t\le y\mid Y_s=y')$. The process $q(s,Y_s)$ is a martingale driven by $B$, and it is therefore orthogonal to $X$. By It\^o's formula, for $\varphi\in C_c^\infty(\R)$,
\[
\E[\varphi(X_t)\,1_{\{Y_t\le y\}}]=\E[\varphi(X_0)\,q(0,Y_0)]+\frac12\int_0^t\E\Big[\varphi''(X_s)\,\sigma^2(s,X_s)\,\frac{Y_s}{M(s,X_s)}\,q(s,Y_s)\Big]\dd s .
\]
We subtract the same formula for $(\tilde X,\tilde Y)$, and integrate by parts in $x$.

In $x$ we regularize by a convolution with a smooth probability density supported in $(-\delta,\delta)$. Let $\Phi_\delta$ and $g_\delta$ be the convolutions of $\Phi$ and of $\frac12\pa_x(\rho\,\mathsf G)$. As $\mathsf S$ does not act on $x$, \eqref{eq:mild} becomes $\Phi_\delta(t)=\int_0^t\mathsf S_{t-s}\,g_\delta(s)\dd s$. From now on $x$ is fixed.

We come to the variable $y$. Since $Y$ does not leave $K$, we have $\gamma=0$ at both ends of $K$, $\beta(\ym)\ge0$ and $\beta(\yp)\le0$. We choose smooth functions $\beta_n$ and $\gamma_n$ with the same properties, which converge to $\beta$ and $\gamma$ uniformly on $K$, and such that $\beta_n$, $\beta_n'$ and $\gamma_n$ are bounded uniformly in $n$. For instance, we replace $\gamma$ by $0$ outside of $K$, take the convolutions of $\beta$ and $\gamma$ with the Gaussian density of variance $1/n$, and add to each of them an affine function which corrects the values at the ends of $K$. These affine functions tend to zero as $n\to\infty$, and $\beta_n'$ is bounded because $\beta$ is Lipschitz. We also approximate $g_\delta$ by functions $g_n$ which are smooth in $y$ and vanish near both ends of $K$, in such a way that the measures $\pa_yg_n$ converge weakly to $\pa_yg_\delta$ and their total variation is at most the one of $\pa_yg_\delta$. Let $\Phi_n$ be defined as $\Phi_\delta$, with $\beta_n$, $\gamma_n$ and $g_n$. Since the coefficients are smooth and $\gamma_n$ vanishes at the ends of $K$, the paths which start inside $K$ do not reach these ends. Hence $\Phi_n$ is smooth in $y$ and vanishes at both ends, and
\[
\pa_t\Phi_n=\frac12\,\pa_y(\gamma_n^2\,\pa_y\Phi_n)-\beta_n\,\pa_y\Phi_n+g_n .
\]
We multiply by $\Phi_n/y$ and integrate by parts in $y$:
\[
\frac12\frac{\dd}{\dd t}\int_K\Phi_n^2\,\frac{\dd y}y
=-\frac12\int_K\gamma_n^2\,|\pa_y\Phi_n|^2\,\frac{\dd y}y+\frac12\int_K\gamma_n^2\,\Phi_n\,\pa_y\Phi_n\,\frac{\dd y}{y^2}
+\frac12\int_K\Big(\frac{\beta_n}y\Big)'\Phi_n^2\dd y+\int_Kg_n\,\Phi_n\,\frac{\dd y}y .
\]
By Young's inequality the second term is at most the absolute value of the first one plus $\frac18\int_K\gamma_n^2\,\Phi_n^2\,\frac{\dd y}{y^3}$. The first three terms are therefore at most $C\int_K\Phi_n^2\,\frac{\dd y}y$, where $C$ does not depend on $n$.

We let $n\to\infty$. The equation of $Y$ has a unique solution, so that its transition probabilities are the limits of those with the coefficients $\beta_n$ and $\gamma_n$. Hence the measures $\pa_y\Phi_n$ converge weakly to $\pa_y\Phi_\delta$. As their total variation is bounded, $\Phi_n\to\Phi_\delta$ in $L^2(K)$ for every $t$, and in the same way $g_n\to g_\delta$. Since $\Phi_n=0$ at $t=0$, we obtain for every $x$
\[
\int_K\Phi_\delta(t)^2\,\frac{\dd y}y\le2C\int_0^t\!\!\int_K\Phi_\delta^2\,\frac{\dd y}y\dd s+2\int_0^t\!\!\int_Kg_\delta\,\Phi_\delta\,\frac{\dd y}y\dd s .
\]

It remains to integrate in $x$. The functions $\Phi$, $m\,\mathsf F$ and $\rho\,\mathsf G$ are square integrable. For the last two this holds because $|\mathsf F|,|\mathsf G|\le1$ and $m\in L^2([0,T]\times\R)$ by Lemma~\ref{lem:marg}. For $\Phi$ we use that the marginals are equal: $|\Phi|$ is at most $\PP(X_t\le x)$ and at most $\PP(X_t>x)$, and hence at most $C/(1+x^2)$. In the term with $g_\delta$ we integrate by parts in $x$, use $\pa_x\Phi=m\,\mathsf F$, and let $\delta\to0$. This gives
\[
\int_\R\int_K\Phi(t)^2\,\frac{\dd y}y\dd x\le2C\int_0^t\!\!\int_\R\int_K\Phi^2\,\frac{\dd y}y\dd x\dd s-\int_0^t\!\!\int_\R m\,\rho\,\Big(\int_K\mathsf F\,\mathsf G\,\frac{\dd y}y\Big)\dd x\dd s ,
\]
which is the integrated form of \eqref{eq:energyPhi}. By Lemma~\ref{lem:monotone} the last term is nonpositive, and Gronwall's lemma gives $\Phi=0$.

All the solutions have therefore the same joint laws, and hence the same function $M$, up to a null set. They all solve \eqref{eq:frozentime}, where $M$ is the function given by Theorem~\ref{thm:main}. We have proved in Section~\ref{sec:strong} that pathwise uniqueness holds for this equation, and uniqueness in law follows by the theorem of Yamada and Watanabe.\qed

\begin{remark}
If $Y$ does not depend on time, then $C=0$, and the proof shows that $\int_\R\int_K\Phi^2\,\frac{\dd y}y\dd x$ is nonincreasing for two solutions with the same marginals and different initial couplings. We do not know if the condition $R\le e^\pi$ can be removed.
\end{remark}

\end{document}